\documentclass[11pt]{amsart}

\usepackage{amsmath,amssymb,amsfonts}
\usepackage[a4paper,margin=1.1in]{geometry}
\usepackage[T1]{fontenc}
\usepackage{lmodern}
\usepackage[expansion=false]{microtype}
\usepackage{enumitem}

\newcommand{\Hom}{\operatorname{Hom}}
\newcommand{\Ext}{\operatorname{Ext}}
\newcommand{\PD}{\operatorname{PD}}
\newcommand{\cd}{\operatorname{cd}}
\newcommand{\ev}{\operatorname{ev}}
\newcommand{\coker}{\operatorname{coker}}
\newcommand{\Z}{\mathbb Z}
\newcommand{\RP}{\mathbb{RP}}
\newcommand{\tM}{\widetilde M}

\newtheorem{theorem}{Theorem}[section]
\newtheorem{lemma}[theorem]{Lemma}
\newtheorem{corollary}[theorem]{Corollary}
\theoremstyle{remark}
\newtheorem{remark}[theorem]{Remark}

\begin{document}

\title[Four-manifolds with $\pi_1$-free second homotopy]{Four-manifolds with
$\pi_1$-free second homotopy and nonzero $k$-invariant}
\author{Mehmetcik Pamuk}
\address{Department of Mathematics, Middle East Technical University, 06800 Ankara, Turkey}
\email{mpamuk@metu.edu.tr}

\subjclass[2020]{Primary 57K40; Secondary 57N65, 55S45, 20J06, 20F65}
\keywords{4-manifolds, second homotopy group, equivariant intersection form,
$k$-invariant, real moment-angle complexes}

\begin{abstract}
We construct closed, oriented, smooth $4$-manifolds $X$ with $\pi_2(X)$ free
of finite rank over $\Z[\pi_1(X)]$ and with first $k$-invariant of any
prescribed order, finite or infinite. The fundamental groups are torsion-free
of cohomological dimension four, and in one family the equivariant
intersection form vanishes identically. The manifolds are obtained from a
non-positively curved cube complex whose vertex links are all homeomorphic to
a closed $3$-manifold $N$, by replacing the vertex cones with simply connected
$4$-manifolds bounded by $N$; the order of the $k$-invariant is the exponent
of $H_1(N;\Z)$. We also show that if a closed, oriented $4$-manifold has
projective $\pi_2$, then its $k$-invariant vanishes if and only if its
equivariant intersection form is nonsingular.
\end{abstract}

\maketitle

\section{Introduction}

Poincar\'e duality makes the intersection form of a closed, oriented
$4$-manifold unimodular modulo torsion, and for simply connected manifolds
this form determines the homotopy type \cite{Whitehead1949,Milnor1958}. In
general, intersections in the universal cover with all deck translates give a
hermitian form on $\pi_2$ over the integral group ring of $\pi_1$. Together
with $\pi_1$, $\pi_2$ and the first $k$-invariant, it is a basic invariant in
the homotopy classification of $4$-manifolds with nontrivial fundamental
group; see, for example, \cite{HambletonKreck1988}. By analogy with the
simply connected case, one might expect this form to be nonsingular, and the
$k$-invariant to vanish, whenever $\pi_2$ is a free module of finite rank. We
show that both can fail.

Let $M$ be a closed, connected, oriented $4$-manifold with fundamental group $\pi$. Let
$\Lambda=\Z[\pi]$ denote the integral group ring with the involution $g\mapsto g^{-1}$,
and let $\pi_2=\pi_2(M)\cong H_2(\tM)$, considered as a left $\Lambda$-module.
Evaluation of cohomology classes on $\pi_2$ gives a map
\[
\ev\colon H^2(M;\Lambda)\longrightarrow\Hom_\Lambda(\pi_2,\Lambda),
\]
and under Poincar\'e duality this map becomes the adjoint of the equivariant
intersection form $s_M$ on $\pi_2$.

Spaggiari \cite[Lemma~2.4]{Spaggiari2003} asserts that $\ev$ is an
isomorphism when $\pi_2$ is a free $\Lambda$-module. The remark after it
deduces that $H^2(\pi;\Lambda)=H^3(\pi;\Lambda)=0$ and
$H^3(\pi;\pi_2)=0$, so that the first $k$-invariant
$k_M\in H^3(\pi;\pi_2)$ vanishes. When $\pi_2$ is free of finite rank,
the vanishing of $H^2(\pi;\Lambda)$ would also give $H^2(\pi;\pi_2)=0$.
The erratum \cite{PamukErratum} discusses the use of these statements in
\cite{Pamuk2011}. Hillman \cite[Section~4]{Hillman2026} questioned
\cite[Lemma~2.4]{Spaggiari2003}, although he knew of no counterexample.
In all his examples $\pi$ is virtually torsion-free and $\ev$ is an
isomorphism, and he asked whether there are examples without these
properties \cite[Section~5]{Hillman2026}.

We start from an aspherical cube complex whose vertex links are all
homeomorphic to a given $3$-manifold $N$, and replace the cones on the links
by simply connected $4$-manifolds bounded by $N$. This does not change the
fundamental group.

For a compact, oriented $4$-manifold $Q$, let $q_Q$ denote its intersection form. We
take homology and cohomology with integral coefficients unless otherwise indicated.

\begin{theorem}\label{thm:main}
Let $N$ be a closed, connected, oriented $3$-manifold and let $Q$ be a compact, simply
connected, oriented smooth $4$-manifold with $\partial Q=N$. Then there is a closed,
oriented, smooth $4$-manifold $X$ with the following properties, where $\pi=\pi_1(X)$
and $\Lambda=\Z[\pi]$.
\begin{enumerate}[label=\textup{(\arabic*)}]
\item $\pi$ is the fundamental group of a finite non-positively curved cube complex $P$
of dimension $4$ with $n\geq2$ vertices. Moreover, $\pi$ is torsion-free and
$\cd\pi=4$.
\item $H_2(Q)$ is free abelian. There is an isomorphism of $\Lambda$-modules
\[
  \pi_2(X)\cong \bigoplus_{i=1}^n\bigl(\Lambda\otimes_\Z H_2(Q)\bigr)
\]
under which $s_X$ is the orthogonal sum of the forms $\varepsilon_i q_Q$,
extended to $\Lambda\otimes_\Z H_2(Q)$, with $\varepsilon_i\in\{\pm1\}$.
In particular, $\pi_2(X)$ is a finitely generated free $\Lambda$-module.
\item As abelian groups,
\[
 H^2(\pi;\Lambda)\cong\Lambda^{\oplus n}\otimes_\Z H_2(N),
 \qquad
 H^3(\pi;\Lambda)\cong\Lambda^{\oplus n}\otimes_\Z H_1(N).
\]
\item $\ev\text{ is an isomorphism}\ \Longleftrightarrow\ k_X=0\ \Longleftrightarrow\ H_1(N)=0$.
\item For every integer $d\geq1$, $d\,k_X=0$ if and only if $d\,H_1(N)=0$.
\end{enumerate}
\end{theorem}

Every closed, connected, oriented $3$-manifold $N$ arises by integral surgery
on a framed link in $S^3$ \cite{Lickorish1962,Wallace1960}. Attaching the
corresponding $2$-handles to $D^4$ gives a filling $Q$ as in
Theorem~\ref{thm:main}. Connected sums of lens spaces and copies of
$S^1\times S^2$ realise every finitely generated abelian group as $H_1(N)$,
while $H_2(N)$ is free abelian of rank $b_1(N)$. By~(5), the order of $k_X$
is the exponent of $H_1(N)$, so it can be any positive integer or infinite.
For instance, the $D^2$-bundle over $S^2$ of Euler number $d\geq2$ has
boundary $L(d,1)$ up to orientation and gives $k_X$ of order exactly $d$.

\begin{corollary}\label{cor:s1s2}
There is a closed, oriented, smooth $4$-manifold $X$ with $\pi_2(X)\cong\Lambda^{\oplus
n}$ for some $n\geq2$, such that $s_X=0$, the evaluation map
$H^2(X;\Lambda)\to\Hom_\Lambda(\pi_2(X),\Lambda)$ is zero, and $H^2(\pi;\Lambda)\cong
H^3(\pi;\Lambda)\cong\Lambda^{\oplus n}$ as abelian groups. In particular,
$H^2(\pi;\pi_2(X))\neq0$ and $k_X$ has infinite order.
\end{corollary}

\begin{proof}
Take $N=S^1\times S^2$ and $Q=D^2\times S^2$ in Theorem~\ref{thm:main}. Then
$H_2(Q)\cong\Z$ and $q_Q=0$, so $\pi_2(X)\cong\Lambda^{\oplus n}$ and $s_X=0$. Also
$H_1(N)\cong H_2(N)\cong\Z$. Finally, $H^2(\pi;\pi_2(X))\cong H^2(\pi;\Lambda)^{\oplus
n}$, and $k_X$ has infinite order by Theorem~\ref{thm:main}(5).
\end{proof}

Since $s_X=0$, the manifold $X$ of Corollary~\ref{cor:s1s2} is strongly
minimal \cite{Hillman2006}, \cite[Definition~1.2]{HPR2015}. As
$\pi_2(X)\ne0$ and $\cd\pi_1(X)=4$, it is a non-aspherical example of the
kind sought in \cite[Problem~1.4]{HPR2015}. Since also
$H^3(\pi;\Lambda)\ne0$, it answers the question of Cavicchioli, Hegenbarth
and Repov\v{s} \cite[p.~536]{CHR2014} whether there are strongly minimal
models $P$ for which $H^3(\pi_1(P);\Z[\pi_1(P)])$ is nonzero.

Corollary~\ref{cor:s1s2} answers the part of Hillman's question concerning $\ev$.
It contradicts \cite[Lemma~2.4]{Spaggiari2003}, the remark after it,
\cite[Corollary~2.5]{Spaggiari2003} and the corresponding assertions at
the beginning of Sections~4 and~6 of \cite{Spaggiari2003}
(see also Remark~\ref{rem:realization}).

Hillman \cite{Hillman2026} has shown that if $\pi$ is torsion-free and
$\pi_2$ is finitely generated and projective, then $\pi$ is either free or of
type FP with $\cd\pi=4$, and that if in addition $H^3(\pi;\Lambda)=0$, then
$\pi$ is a free product of $\PD_4$-groups and a free group. The groups in
Theorem~\ref{thm:main} are of the second kind, with $H^3(\pi;\Lambda)\ne0$
whenever $H_1(N)\ne0$. They have finite index in right-angled Coxeter
groups, so Davis' formula \cite{Davis1998} also computes $H^*(\pi;\Lambda)$
(Remark~\ref{rem:davis}). As $H_4(\pi;\Z)\cong\Z$ (Lemma~\ref{lem:P}), they
do not satisfy the hypothesis $H_4(\pi;\Z)=H_5(\pi;\Z)=0$ of
\cite[Theorem~1.1]{Spaggiari2003}; under an additional hypothesis on the end
module, Hillman \cite[Section~2]{Hillman2026} shows that only free groups
satisfy the hypotheses of that theorem.

The vanishing of $H^2(\pi;\pi_2)$ alone does not imply $k_M=0$.

\begin{corollary}\label{cor:rp3}
There is a closed, oriented, smooth $4$-manifold $X$ with $\pi_2(X)\cong\Lambda^{\oplus
n}$ for some $n\geq2$, such that $H^2(\pi;\Lambda)=0$ and
$H^3(\pi;\Lambda)\cong(\Lambda/2\Lambda)^{\oplus n}$ as abelian groups. In particular,
$H^2(\pi;\pi_2(X))=0$, but $k_X$ is nonzero and has order two.
\end{corollary}

\begin{proof}
Take the $D^2$-bundle $Q$ over $S^2$ of Euler number $2$. Then
$N=\RP^3$, $H_2(Q)\cong\Z$, $q_Q=(2)$, $H_2(N)=0$ and $H_1(N)\cong\Z/2$.
Now apply Theorem~\ref{thm:main}(2), (3) and~(5).
\end{proof}

\subsection*{Methodology}
I constructed the manifolds by replacing the cone neighbourhoods of the
vertices of real moment-angle complexes, or of suitable double covers, by
simply connected fillings. I computed the equivariant intersection forms on
the universal covers and used dimension shifting to relate the evaluation map
to the $k$-invariant. The proofs use no external data or computer
calculations.

I used Claude (Anthropic), most recently Claude Opus~5.5, to edit the
language of the manuscript, to check the \LaTeX{} source, to review the
arguments and to suggest related references. I have verified all of the
mathematics and the references, and take full responsibility for the content.

\section{The evaluation map and the $k$-invariant}

For a left $\Lambda$-module $L$, let $L^*=\overline{\Hom_\Lambda(L,\Lambda)}$, where the
bar denotes the left module structure obtained via the involution, and let $\hat
s_M\colon\pi_2\to\pi_2^*$ be the adjoint of $s_M$. Let $c\colon M\to K(\pi,1)$ be the
classifying map. Apart from the description of the last map, part (a) of the following
lemma is \cite[sequence~(2)]{Hillman2026}. We include a proof, since we need this
description.

\begin{lemma}\label{lem:ev}
Let $M$ be a closed, oriented $4$-manifold.
\begin{enumerate}[label=\textup{(\alph*)}]
\item There is an exact sequence
\[
0\longrightarrow H^2(\pi;\Lambda)
 \xrightarrow{\ c^*\ } H^2(M;\Lambda)
 \xrightarrow{\ \ev\ } \Hom_\Lambda(\pi_2,\Lambda)
 \xrightarrow{\ \kappa\ } H^3(\pi;\Lambda)\longrightarrow0,
\]
where $\kappa(f)=f_*k_M$. Under Poincar\'e duality $\overline{H^2(M;\Lambda)}\cong\pi_2$
the evaluation map $\ev$ becomes $\hat s_M$.
\item If $k_M=0$, then $\ev$ is onto. If $\pi_2$ is a finitely generated projective
$\Lambda$-module and $\ev$ is onto, then $k_M=0$. In particular, if $\pi_2$ is finitely
generated and projective, then $k_M=0$ if and only if $H^3(\pi;\Lambda)=0$.
\end{enumerate}
\end{lemma}

\begin{proof}
(a) Let $C=C_*(\tM)$, let $Z_i$ and $B_i$ denote the cycles and boundaries in $C_i$, and
put $D=C_2/B_2$. Since $\tM$ is simply connected, $B_1=Z_1$ and $\pi_2=Z_2/B_2\subset
D$, and $\partial_2$ induces a map $\bar\partial_2\colon D\to C_1$ with
kernel $\pi_2$ and image $Z_1$. By \cite{MacLaneWhitehead1950}, see also
\cite[Section~1]{HambletonKreck1988}, $k_M$ is the class in
$\Ext^3_\Lambda(\Z,\pi_2)=H^3(\pi;\pi_2)$ of the exact sequence
\[
 0\longrightarrow\pi_2\longrightarrow D\xrightarrow{\ \bar\partial_2\ }
 C_1\longrightarrow C_0\longrightarrow\Z\longrightarrow0.
\]
Since $C_0$ and $C_1$ are free, dimension shifting along $0\to Z_1\to C_1\to
C_0\to\Z\to0$ gives an isomorphism $\Ext^3_\Lambda(\Z,L)\cong\Ext^1_\Lambda(Z_1,L)$, and
an isomorphism of $H^2(\pi;L)$ with the cokernel of
$\Hom_\Lambda(C_1,L)\to\Hom_\Lambda(Z_1,L)$, both natural in the module $L$. Under the
first isomorphism $k_M$ corresponds to the class $\xi$ of the extension $0\to\pi_2\to
D\to Z_1\to0$, and so $f_*k_M$ corresponds to $f_*\xi$.

Since $B_2$ is the image of $C_3$, the $2$-cocycles of $\Hom_\Lambda(C,\Lambda)$ are the
homomorphisms $D\to\Lambda$. Hence $H^2(M;\Lambda)$ is the cokernel of the coboundary
$\delta\colon\Hom_\Lambda(C_1,\Lambda)\to\Hom_\Lambda(D,\Lambda)$,
$\delta(g)=g\circ\bar\partial_2$, and $\ev$ is induced by restriction to $\pi_2$.
Composition with $D\to D/\pi_2\cong Z_1$ identifies $\Hom_\Lambda(Z_1,\Lambda)$ with the
homomorphisms $D\to\Lambda$ that vanish on $\pi_2$, that is, with the kernel of the
restriction map, and $\delta$ is the restriction
$\Hom_\Lambda(C_1,\Lambda)\to\Hom_\Lambda(Z_1,\Lambda)$ followed by this identification.
Therefore the kernel of $\ev$ is the cokernel of
$\Hom_\Lambda(C_1,\Lambda)\to\Hom_\Lambda(Z_1,\Lambda)$, that is, $H^2(\pi;\Lambda)$.
This identification is induced by $c^*$. Indeed, we can extend
$C_2\to C_1\to C_0\to\Z\to0$ to a free resolution of $\Z$,
since the sequence is exact at $C_1$ and $C_0$. We can then model $c$ by a chain map
that is the identity through degree two.

Applying $\Hom_\Lambda(-,L)$ to $0\to\pi_2\to D\to Z_1\to0$ gives
an exact sequence
\[
\Hom_\Lambda(D,L)\longrightarrow\Hom_\Lambda(\pi_2,L)
 \xrightarrow{\ \partial_L\ }\Ext^1_\Lambda(Z_1,L)
 \longrightarrow\Ext^1_\Lambda(D,L).
\]
By \cite[Theorem~XIV.1.1]{CartanEilenberg1956},
$\partial_{\pi_2}(\mathrm{id}_{\pi_2})=\xi$.
Naturality in $L$ therefore gives, for every $f\colon\pi_2\to\Lambda$,
\[
 \partial_\Lambda(f)=f_*\partial_{\pi_2}(\mathrm{id}_{\pi_2})=f_*\xi.
\]
This is the class of the pushout of the extension along $f$. Under
dimension shifting it corresponds to $f_*k_M=\kappa(f)$. For $L=\Lambda$
the image of the first map is the image of $\ev$, so exactness gives
$\operatorname{im}\ev=\ker\kappa$.

Finally, $\Ext^1_\Lambda(D,\Lambda)$ is the cokernel of the restriction map
$\Hom_\Lambda(C_2,\Lambda)\to\Hom_\Lambda(B_2,\Lambda)$, and composition with
$\partial_3\colon C_3\to B_2$ identifies it with a subgroup of $H^3(M;\Lambda)\cong
H_1(\tM)=0$. Hence $\kappa$ is onto. For the identification of $\ev$ with the adjoint of
the equivariant intersection form, see \cite[Chapter~5]{Wall1999} and
\cite[Lemma~2.3]{Spaggiari2003}. Recall that $s_M(x,y)$ is built from the
intersection numbers in $\tM$ of $x$ with the translates $gy$, $g\in\pi$.

(b) If $k_M=0$, then $\kappa=0$, so $\ev$ is onto by (a). Now let $\pi_2$ be finitely
generated and projective, and assume that $\ev$ is onto, so that $\kappa=0$. Choose a
split injection $\iota\colon\pi_2\to\Lambda^{\oplus r}$.
For each coordinate projection $p_j\colon\Lambda^{\oplus r}\to\Lambda$,
\[
  (p_j)_*(\iota_*k_M)=(p_j\iota)_*k_M=\kappa(p_j\iota)=0.
\]
Thus every coordinate of $\iota_*k_M$ in $H^3(\pi;\Lambda)^{\oplus r}$
vanishes. Since $\iota_*$ is split injective, $k_M=0$. The last statement now follows from (a).
\end{proof}

The next lemma removes the finiteness assumption when $\ev$ is onto.

\begin{lemma}\label{lem:fg}
Let $M$ be a closed, oriented $4$-manifold such that $\pi_2$ is a projective
$\Lambda$-module. If $\ev$ is onto, then $\pi_2$ is finitely generated.
\end{lemma}

\begin{proof}
The manifold $M$ has the homotopy type of a finite CW complex
\cite{KirbySiebenmann1977}. Hence $\pi$ is finitely presented and
$\Lambda$ is countable. As a subquotient of a finitely generated free
$\Lambda$-module, $H^2(M;\Lambda)$ is countable. Surjectivity of $\ev$
implies that $\Hom_\Lambda(\pi_2,\Lambda)$ is countable as well.

Choose a split injection $j\colon\pi_2\to\bigoplus_{i\in I}\Lambda$ and let
$j_i\colon\pi_2\to\Lambda$ be its coordinates. Suppose that infinitely many $j_i$ are
nonzero. Choose $i_1$ with $j_{i_1}\neq0$ and $x_1\in\pi_2$ with $j_{i_1}(x_1)\neq0$.
Inductively, choose $i_k$ outside the supports of $j(x_1),\dots,j(x_{k-1})$ with
$j_{i_k}\neq0$, and $x_k\in\pi_2$ with $j_{i_k}(x_k)\neq0$. Then $j_{i_l}(x_k)=0$ for
$l>k$.

For $S\subseteq\{1,2,\dots\}$, the sum $F_S=\sum_{k\in S}j_{i_k}$ is a well-defined
homomorphism $\pi_2\to\Lambda$, since each $j(x)$ has finite support. If $S\neq S'$ and
$k$ is the least element of their symmetric difference, then
\[
   F_S(x_k)-F_{S'}(x_k)=\pm j_{i_k}(x_k)\neq0.
\]
Thus the $F_S$ are uncountably many distinct elements of $\Hom_\Lambda(\pi_2,\Lambda)$,
a contradiction. Hence $j$ takes values in $\bigoplus_{i\in F}\Lambda$ for a finite set
$F\subseteq I$, and $\pi_2$ is a direct summand of this module.
\end{proof}

\begin{corollary}\label{cor:k}
Let $M$ be a closed, oriented $4$-manifold such that $\pi_2$ is a projective $\Lambda$-module. Then
\[
 k_M=0 \ \Longleftrightarrow\ \ev\text{ is onto}
 \ \Longleftrightarrow\ \ev\text{ is an isomorphism}
 \ \Longleftrightarrow\ H^3(\pi;\Lambda)=0.
\]
In that case $\pi_2$ is finitely generated and $H^2(\pi;\Lambda)=0$.
\end{corollary}

\begin{proof}
By Lemma~\ref{lem:ev}(a), $\ev$ is onto if and only if $H^3(\pi;\Lambda)=0$. If $k_M=0$,
then $\ev$ is onto by Lemma~\ref{lem:ev}(b). If $\ev$ is onto, then $\pi_2$ is finitely
generated by Lemma~\ref{lem:fg}, and so $k_M=0$ by Lemma~\ref{lem:ev}(b).

It remains to show that $\ev$ is injective when it is onto. In that case $\hat s_M$ is
onto. Let $x\in\pi_2$ with $\hat s_M(x)=0$, that is, $s_M(x,y)=0$ for all $y\in\pi_2$.
Since $s_M$ is hermitian, $s_M(y,x)=0$ for all $y$, so every functional in the image of
$\hat s_M$ vanishes on $x$. But $\hat s_M$ is onto, so every $\Lambda$-linear functional
on $\pi_2$ vanishes on $x$, and since $\pi_2$ is projective, hence a submodule of a free
module, we get $x=0$. Finally, $H^2(\pi;\Lambda)$ is the kernel of $\ev$ by
Lemma~\ref{lem:ev}(a). In the proof of \cite[Theorem~5]{Hillman2026}, Hillman deduces
the injectivity of a surjective adjoint from the weak finiteness of group rings.
\end{proof}

\section{Real moment-angle complexes}

Let $N$ be a closed, connected, oriented $3$-manifold. By Moise's theorem
\cite{Moise1977}, $N$ has a triangulation, any two triangulations of $N$ are PL
homeomorphic, and every triangulation of $N$ is combinatorial. Let $K$ be a flag
triangulation of $N$ with vertex set $\{1,\dots,m\}$. For instance, we can take the
barycentric subdivision of any triangulation. Recall that the real moment-angle complex
of $K$ \cite{BuchstaberPanov2015} is the cube complex $P\subset[-1,1]^m$ formed by the
cubes
\[
C(\sigma,\varepsilon)=\{x\in[-1,1]^m : x_j=\varepsilon_j\text{ for } j\notin\sigma\},
\qquad \sigma\in K\cup\{\emptyset\},\ \varepsilon\in\{\pm1\}^{\{1,\dots,m\}\smallsetminus\sigma}.
\]
The vertices of $P$ are the points of $\{\pm1\}^m$. Since $P$ contains every edge of
$[-1,1]^m$, it is connected, and the link of every vertex is $K$. For
$\sigma\neq\emptyset$, the link of $C(\sigma,\varepsilon)$ is the link of $\sigma$ in
$K$, which is a PL sphere of dimension $2-\dim\sigma$. Hence every point of $P$ other
than a vertex has a neighbourhood which is a PL $4$-ball.

Let $P^\circ$ denote the complement in $P$ of the open neighbourhoods
$U_\varepsilon=\{x\in P:|x_j-\varepsilon_j|<1/2\text{ for all }j\}$ of the vertices
$\varepsilon$. These neighbourhoods are disjoint open cones on $K$. Therefore $P^\circ$
is a compact PL $4$-manifold whose boundary consists of copies of $K$, one for each
vertex. Since $P$ and $K$ are connected, so is $P^\circ$.

\begin{lemma}\label{lem:P}
After replacing $P$ by a covering of degree at most two, the following hold.
\begin{enumerate}[label=\textup{(\alph*)}]
\item $P$ is a finite non-positively curved cube complex whose vertex links are copies
of $K$. In particular, $P$ is aspherical.
\item $P^\circ$, the complement of the open cone neighbourhoods of the vertices, is a
compact, connected, orientable PL $4$-manifold, and each of its boundary components is
PL homeomorphic to $N$.
\item $\pi=\pi_1(P)$ is torsion-free, $H_4(\pi;\Z)\cong\Z$ and $\cd\pi=4$.
\end{enumerate}
\end{lemma}

\begin{proof}
Since $K$ is flag, $P$ is non-positively curved by Gromov's link condition
\cite[Theorem~II.5.20]{BridsonHaefliger1999}. Hence its universal cover is CAT(0)
\cite[Theorem~II.4.1]{BridsonHaefliger1999}, and $P$ is aspherical. Every boundary
component of $P^\circ$ is PL homeomorphic to $K$, hence to $N$, and so it is orientable.
Therefore the orientation character of $P^\circ$ is trivial on the fundamental groups of
the boundary components. By the van Kampen theorem, $\pi_1(P)$ is the quotient of
$\pi_1(P^\circ)$ by the normal subgroup generated by these fundamental groups, so the
orientation character factors through $\pi_1(P)$. If it is nontrivial, we pass to the
corresponding double covering of $P$, which is again a finite cube complex with vertex
links $K$. This proves (a) and (b).

Since $P$ is a finite aspherical $4$-complex, $\pi$ is torsion-free and $\cd\pi\leq4$.
By excision, $H_4(\pi;\Z)=H_4(P;\Z)\cong H_4(P^\circ,\partial P^\circ;\Z)\cong\Z$, so
$\cd\pi=4$.
\end{proof}

\section{Proof of Theorem~\ref{thm:main}}

Let $P$ be as in Lemma~\ref{lem:P}, with $P^\circ$ oriented, and let
$n\geq2$ be the number of vertices of $P$. Give $Q$ the PL structure
of a smooth triangulation. For each vertex $w$ of $P$, let $N_w$ be
the corresponding component of $\partial P^\circ$ with its boundary
orientation. By Moise's theorem we may choose a PL homeomorphism
$h_w\colon N\to N_w$. Set $\varepsilon_w=1$ if $h_w$ reverses orientation
and $\varepsilon_w=-1$ otherwise. Then $h_w\colon\partial(\varepsilon_w Q)
\to N_w$ reverses orientation, where $\varepsilon_w Q$ denotes $Q$ with
its orientation multiplied by $\varepsilon_w$. Gluing a copy of
$\varepsilon_w Q$ to $P^\circ$ along each $h_w$ gives a closed, oriented
PL $4$-manifold $X$. By \cite{HirschMazur1974}, $X$ admits a compatible
smooth structure.

By van Kampen's theorem, gluing a simply connected filling along $N_w$
has the same effect on the fundamental group as gluing a cone on $N_w$.
Hence $\pi_1(X)\cong\pi_1(P)=\pi$, proving~(1) by Lemma~\ref{lem:P}.

Let $\widetilde P\to P$ be the universal cover, with vertex set $V$,
a free $\pi$-set with $n$ orbits. The preimage $\widetilde P^\circ$ of
$P^\circ$ is connected since $\pi_1(P^\circ)\to\pi$ is onto, although
this cover of $P^\circ$ need not be universal. Since $\pi_1(N_w)$ maps
trivially to $\pi$, each boundary component $N_v$ over $N_w$ maps
homeomorphically onto it. The restriction of the universal cover of $X$ to $P^\circ$ is
$\widetilde P^\circ$, since both covers correspond to the kernel
of $\pi_1(P^\circ)\to\pi$.

It follows that $\widetilde X=\widetilde P^\circ\cup
\bigcup_{v\in V}Q_v$, where $Q_v$ is a copy of $\varepsilon_w Q$ attached
along $N_v$ for $v$ over $w$. The group $\pi$ permutes these copies
freely by orientation-preserving homeomorphisms.

Put $B=\bigsqcup_{v\in V}N_v$ and $F=\bigsqcup_{v\in V}Q_v$.
Since $\widetilde P$ and the cones are contractible, the
Mayer--Vietoris sequence for
$\widetilde P=\widetilde P^\circ\cup\bigcup_v\mathrm{cone}(N_v)$
shows that the inclusion $B\hookrightarrow\widetilde P^\circ$ induces
isomorphisms on $H_1$ and $H_2$. In the Mayer--Vietoris sequence for
$\widetilde X=\widetilde P^\circ\cup F$, the map
\[
 H_q(B)\longrightarrow H_q(\widetilde P^\circ)\oplus H_q(F)
\]
therefore has an isomorphism as its first component for $q=1,2$.
For $q=1$ it is injective, and for $q=2$ its cokernel is identified
with $H_2(F)$ by inclusion of the second summand. Thus we obtain
isomorphisms of $\Lambda$-modules
\[
\pi_2(X)\cong H_2(\widetilde X)\cong\bigoplus_{v\in V}H_2(Q_v)
\cong\bigoplus_{w}\bigl(\Lambda\otimes_\Z H_2(Q)\bigr),
\]
where $w$ runs over the vertices of $P$.

Since $H_1(Q)=0$ and $\partial Q$ is connected, the exact sequence of the pair
$(Q,\partial Q)$ gives $H_1(Q,\partial Q)=0$. By Lefschetz duality $H^3(Q)\cong
H_1(Q,\partial Q)=0$, so $H_2(Q)$ is free abelian by the universal coefficient theorem.
Therefore $\pi_2(X)$ is a finitely generated free $\Lambda$-module, and
Lemma~\ref{lem:ev}(b) and Corollary~\ref{cor:k} apply to $X$.

Choose one lift $v$ of each vertex $w$ of $P$ and represent classes in
$H_2(Q_v)$ by cycles in the interior of $Q_v$. The chosen copies lie
in distinct $\pi$-orbits and each has trivial stabiliser. Hence cycles
in different chosen copies are disjoint from all translates of one
another. Within a single copy only the identity translate can contribute
to the intersection number. The resulting diagonal block is the
extension of $\varepsilon_w q_Q$ to $\Lambda$. This proves~(2). It also shows that
$\hat s_X$ is the direct sum of the maps
$\varepsilon_w\,\mathrm{id}_\Lambda\otimes\hat q_Q$. Since $\Lambda$
is free over $\Z$, we obtain
\[
 \ker\hat s_X\cong\Lambda^{\oplus n}\otimes_\Z\ker\hat q_Q,
 \qquad
 \coker\hat s_X\cong\Lambda^{\oplus n}\otimes_\Z\coker\hat q_Q.
\]

Since $H_1(Q)=0$, Lefschetz duality and the universal coefficient
theorem identify $\hat q_Q$ with the map $H_2(Q)\to H_2(Q,\partial Q)$.
As $H_3(Q,\partial Q)\cong H^1(Q)=0$, the exact sequence of the pair
$(Q,\partial Q)$ gives
\[
 0\longrightarrow H_2(N)\longrightarrow H_2(Q)
 \xrightarrow{\ \hat q_Q\ }\Hom_\Z(H_2(Q),\Z)
 \longrightarrow H_1(N)\longrightarrow0.
\]
Now (3) follows from Lemma~\ref{lem:ev}(a). By Corollary~\ref{cor:k}, each of the first
two conditions in~(4) is equivalent to $H^3(\pi;\Lambda)=0$, which by~(3) is equivalent
to $H_1(N)=0$.

For~(5), let $d\geq1$. We claim that
\[
  d\,k_X=0 \quad\Longleftrightarrow\quad d\,H^3(\pi;\Lambda)=0.
\]
Indeed, if $d\,k_X=0$, then $d\,\kappa(f)=f_*(d\,k_X)=0$ for every $f$.
Surjectivity of $\kappa$ in Lemma~\ref{lem:ev}(a) gives the forward implication.
Conversely, $\pi_2(X)$ is free of finite rank, so $H^3(\pi;\pi_2(X))$ is a finite direct
sum of copies of $H^3(\pi;\Lambda)$, and $d\,H^3(\pi;\Lambda)=0$ implies $d\,k_X=0$. By
(3), $H^3(\pi;\Lambda)\cong\Lambda^{\oplus n}\otimes_\Z H_1(N)$ is a nonempty direct sum
of copies of $H_1(N)$. Hence $d\,H^3(\pi;\Lambda)=0$ if and only if $d\,H_1(N)=0$. \qed

\begin{remark}\label{rem:davis}
The universal cover $\widetilde P$ is the Davis complex of the right-angled
Coxeter group $W_K$ with nerve $K$, and $\pi$ is a torsion-free subgroup of
finite index in $W_K$ \cite{BuchstaberPanov2015}. So Theorem~\ref{thm:main}(3)
also follows from Davis' formula \cite[Theorem~A and
Corollary~4.4]{Davis1998}, which writes $H^i(\pi;\Lambda)$ as a direct sum,
indexed by $W_K$, of groups isomorphic to $\widetilde
H^{i-1}(K\smallsetminus\sigma)$ with $\sigma\in K\cup\{\emptyset\}$. Each
$K\smallsetminus\sigma$ is $N$ or is homotopy equivalent to $N$ minus a
point, so these summands are $H^1(N)\cong H_2(N)$ for $i=2$ and
$H^2(N)\cong H_1(N)$ for $i=3$.
\end{remark}

\begin{remark}
If $H_1(N)=0$, then every link in $P$ is a homology sphere, so $\widetilde P$
is a contractible orientable homology $4$-manifold. By Poincar\'e duality,
$H^i(\pi;\Lambda)\cong H^i_c(\widetilde P)\cong H_{4-i}(\widetilde P)$, which
is $\Z$ for $i=4$ and $0$ otherwise. Since $\pi$ is of type FP, it is a
$\PD_4$-group \cite[Section~VIII.10]{Brown1982}, in agreement with
\cite[Corollary~6]{Hillman2026}.
\end{remark}

\begin{remark}\label{rem:realization}
The proof of Lemma~\ref{lem:ev}(a) applies to finite oriented
Poincar\'e $4$-complexes, since the only manifold property it uses is
Poincar\'e duality. Let $Y$ be such a complex with $\pi_1(Y)\cong\pi$. If the evaluation
map of $Y$ is onto, then $H^3(\pi;\Lambda)=0$. This is the case, for example, if
$\pi_2(Y)=0$ or if $\hat s_Y$ is an isomorphism. Now let $X$ and $\pi$ be as in
Corollary~\ref{cor:s1s2}, so that $H^3(\pi;\Lambda)\neq0$. Let $X'$ be the complex
obtained from $X$ by attaching $3$-cells along a $\Lambda$-basis of $\pi_2(X)$. Then
$\pi_1(X')=\pi$ and $\pi_2(X')=0$, so $X'$ is not a Poincar\'e $4$-complex, contrary to
\cite[Lemma~6.2]{Spaggiari2003}. Similarly, no such $Y$ has intersection form
$\langle1\rangle$ on $\Lambda$, contrary to \cite[Proposition~6.1]{Spaggiari2003}.
\end{remark}

\subsection*{Acknowledgement}
This note grew out of a question of the referee of \cite{PamukErratum}, who asked
whether a closed $4$-manifold with free $\pi_2$ can have $H^2(\pi;\pi_2)\neq0$. I would
like to thank the referee for this question, and Jonathan Hillman for his comments on
Lemma~\ref{lem:ev}, which led to its present form.

\end{document}